\documentclass[11pt]{article}
\usepackage[margin = 25mm]{geometry}
\usepackage{xcolor}
\definecolor{darkblue}{rgb}{0,0,0.5}
\usepackage[
bookmarksopen=true,
bookmarksopenlevel=1,
colorlinks=true,
linkcolor=darkblue,
linktoc=page,
citecolor=darkblue,
urlcolor=darkblue
]{hyperref}
\usepackage{amsmath}
\usepackage{amsfonts}
\usepackage{amssymb}
\usepackage{amsthm}
\usepackage{mathrsfs}
\usepackage{cases}
\usepackage{enumerate}
\usepackage{enumitem}
\usepackage{tikz} 
\usetikzlibrary{positioning, calc}
\usepackage[ruled]{algorithm2e}
\usepackage[backend = biber, doi = false, isbn = false, url=false, maxnames=222]{biblatex}
\renewbibmacro{in:}{}
\newtheorem{thm}{Theorem}[section]

\newtheorem{conj}[thm]{Conjecture}

\theoremstyle{definition}
\newtheorem{defin}[thm]{Definition}

\newtheoremstyle{break}
{\topsep}{\topsep}%
{}{}%
{\bfseries}{}%
{\newline}{}%
\theoremstyle{break}

\def\eref#1{$(\ref{#1})$}
\def\sref#1{\S$\ref{#1}$}

\def\tref#1{Theorem~$\ref{#1}$}

\def\dref#1{Definition~$\ref{#1}$}

\newcommand{\pbd}{\textnormal{PBD}}

\renewcommand{\geq}{\geqslant}
\renewcommand{\leq}{\leqslant}
\renewcommand{\ge}{\geqslant}
\renewcommand{\le}{\leqslant}
\renewcommand{\emptyset}{\varnothing}

\newcommand{\ipbd}{\textnormal{IPBD}}

\newcommand{\sbibd}{\textnormal{sub-PBD}}
\newcommand{\B}{\mathcal{B}}

\renewcommand{\P}{\mathcal{P}}
\newcommand{\cH}{\mathcal{H}}
\renewcommand{\epsilon}{\varepsilon}

\makeatletter
\g@addto@macro\bfseries{\boldmath}
\makeatother

\title{Existence of incomplete block designs}
\author{Jack Allsop\\
	\small Institut für Mathematik\\[-0.5ex]
	\small Freie Universität Berlin\\[-0.5ex]
	\small 14195 Berlin, Germany\\
	\small\tt allsop@mi.fu-berlin.de
	\and
	Stefan Glock\\
	\small Fakultät für Informatik und Mathematik\\[-0.5ex]
	\small Universität Passau\\[-0.5ex]
	\small 94032 Passau, Germany\\
	\small\tt stefan.glock@uni-passau.de}
\date{}

\begin{document}
	
	\maketitle
	
	\begin{center}
		\itshape Dedicated to Alexander Rosa on the occasion of his 90th birthday
	\end{center}
	
	\vspace*{0.1cm}
	
	\begin{abstract}
		We resolve the asymptotic existence of incomplete pairwise balanced designs of any index with a single block size. As a consequence, we prove a 2016 conjecture of Dukes, Lamken, and Ling. 
	\end{abstract}

	\section{Introduction} 
	
	Combinatorial design theory is the study of arranging objects according to predetermined rules. Combinatorial designs have been studied for centuries for reasons including their many connections with other scientific areas such as group theory and computer science, as well as their real-world applications, notably to the design of statistical experiments and error-correcting codes. Famous examples of designs are Latin squares, projective planes, and Hadamard matrices. In this paper, we are concerned with balanced incomplete block designs.
	
	\subsection{Incomplete block designs}
	
	\begin{defin}\label{d:PBD}
		Let $v$, $k \geq 2$, and $\lambda$ be positive integers. A \emph{pairwise balanced design} $\pbd(v, k, \lambda)$ is a pair $(V, \B)$ where $V$ is a $v$-set, whose elements are called points, and $\B$ is a collection of $k$-subsets of $V$, called blocks, such that each pair of distinct points occurs together in exactly $\lambda$ blocks.
	\end{defin}
	
	It is generally more standard to use the notation $\textnormal{BIBD}(v, k, \lambda)$ for the object in \dref{d:PBD}. We have chosen to use this notation, similar to, for example,~\cite{Conj, IBIBD_prev}. Usually the term pairwise balanced design refers to a more general object than that in \dref{d:PBD} where different block sizes are allowed. However, throughout this paper, the term pairwise balanced design will always refer to the objects in \dref{d:PBD} and we will often use the acronym PBD to refer to these objects.
	
	PBDs are fundamental and classical combinatorial designs that have applications to areas such as finite geometry and experimental design. See~\cite[Section I.2]{handbook} for a survey on the topic.
	
	Let $G$ be a multigraph and let $H$ be a graph. A \emph{copy} of $H$ in $G$ is a subgraph of $G$ that is isomorphic to $H$. An \emph{$H$-decomposition} of $G$ is a partition of the edge set of $G$ into sets, each of which forms the edge set of a copy of $H$ in $G$.
	A $\pbd(v, k, \lambda)$ is equivalent to a $K_k$-decomposition of the $\lambda$-fold complete graph on $v$ vertices, $\lambda K_v$. 
	
	There are some obvious necessary divisibility conditions that must be satisfied in order for a $\pbd(v, k, \lambda)$ to exist, namely
	\begin{align}
		&\lambda(v-1) \equiv 0 \bmod k-1,\text{ and}\label{e:bibd_cond_1}\\
		&\lambda v(v-1) \equiv 0 \bmod k(k-1).\label{e:bibd_cond_2}
	\end{align}
	
	In a series of highly influential papers in combinatorics~\cite{W1, W2, W3}, Wilson resolved the asymptotic existence of PBDs.
	
	\begin{thm}\label{t:Wilson}
		For any positive integers $k \geq 2$ and $\lambda$, there exists a $v_0 = v_0(k, \lambda)$ such that if $v \geq v_0$ is a positive integer and \eref{e:bibd_cond_1} and \eref{e:bibd_cond_2} are satisfied, then there exists a $\pbd(v, k, \lambda)$.
	\end{thm}
	
	The main object of this paper is the following useful generalisation of PBDs.
	
	\begin{defin}
		Let $v$, $w \leq v$, $k \geq 2$, and $\lambda$ be positive integers. An \emph{incomplete pairwise balanced design} $\ipbd(v, w, k, \lambda)$ is a triple $(V, W, \B)$ where $V$ is a $v$-set, whose elements are called points, $W \subset V$ is a proper subset of $V$ of cardinality $w$ called the hole, and $\B$ is a collection of $k$-subsets of $V$, called blocks, such that:
		\begin{itemize}
			\item no pair of distinct elements from $W$ appear together in a block, and
			\item every pair of distinct elements not both in $W$ appear together in exactly $\lambda$ blocks.
		\end{itemize}
	\end{defin}
	Analogously as for pairwise balanced designs, we will use the acronym IPBD to refer to incomplete pairwise balanced designs. IPBDs are important objects to study for many reasons. For example, many explicit constructions of designs, including block designs and mutually orthogonal Latin squares, use incomplete designs as key ingredients (see~\cite[Section 6]{IBIBD_prev}). There are also real world applications of IPBDs~\cite{BCCGLM05}. IPBDs are also very closely related to block designs with subdesigns, which will be discussed shortly. 
	
	An $\ipbd(v, w,k,\lambda)$ is equivalent to a $K_k$-decomposition of the multigraph $\lambda K_v - \lambda K_w$.
	As is the case for PBDs, there are some obvious necessary conditions for the existence of an IPBD. Namely, if an $\ipbd(v, w, k, \lambda)$ exists, then
	\begin{align}
		&\lambda(v-1) \equiv \lambda(w-1) \equiv 0 \bmod k-1,\label{e:ibibd_cond_1}\\
		&\lambda (v(v-1)-w(w-1)) \equiv 0 \bmod k(k-1),\text{ and}\label{e:ibibd_cond_2}\\
		&v \geq (k-1)w+1.\label{e:ibibd_cond_3}
	\end{align}
	We remark that these divisibility conditions do not force that a $\pbd(v, k, \lambda)$ or a $\pbd(w, k, \lambda)$ exists, even if $v$ and $w$ are very large (for instance, when $\lambda=1$, $k=3$ and $v,w$ are both even.)
	
	The major topic of this paper is the existence of IPBDs. Given their utility in design theory, the existence problem has received considerable attention. The $(k, \lambda)=(3, 1)$ case (i.e. incomplete Steiner triple systems) was solved in two papers, one by Doyen and Wilson~\cite{subSteiner} and another by Mendelsohn and Rosa~\cite{MR83}. Later, the existence problem for $k=3$ and general $\lambda$ was entirely resolved by Stern~\cite{S80}.
	Following many partial results (see, e.g.,~\cite{PR88, RS89}), the existence problem for $k=4$ and general $\lambda$ was also completely resolved~\cite{KW93}. For general $k$, the previously best known existence result is due to Dukes and Lamken~\cite{IBIBD_prev}.
	
	\begin{thm}\label{t:ibibd_prev}
		For any $\epsilon>0$ and any positive integers $k \geq 2$ and $\lambda$, there exists $v_0 = v_0(\epsilon, k, \lambda)$ such that if $v \geq v_0$, $v \geq (k-1+\epsilon)w+1$, and \eref{e:ibibd_cond_1} and \eref{e:ibibd_cond_2} are satisfied, then there exists an $\ipbd(v, w, k, \lambda)$.    
	\end{thm}
	
	The $\lambda=1$ case of \tref{t:ibibd_prev} was proved by Dukes, Lamken, and Ling~\cite{Conj}. In that paper, they posed the following conjecture, that the $\epsilon$ can be removed from their result.

	\begin{conj}\label{cj:ibibd}
		For any $k \geq 2$, there exists $v_0 = v_0(k)$ such that if $v \geq v_0$ and \eref{e:ibibd_cond_1}, \eref{e:ibibd_cond_2}, and \eref{e:ibibd_cond_3} are satisfied with $\lambda=1$, then there exists an $\ipbd(v, w, k, 1)$.
	\end{conj}
	
	The main result of this paper resolves their conjecture. In fact, it proves the asymptotic existence of IPBDs satisfying the necessary conditions for all fixed $\lambda$.

	\begin{thm}\label{t:ibibd}
		For any positive integers $k \geq 2$ and $\lambda$, there exists $v_0 = v_0(k, \lambda)$ such that if $v \geq v_0$ and \eref{e:ibibd_cond_1}, \eref{e:ibibd_cond_2}, and \eref{e:ibibd_cond_3} are satisfied, then there exists an $\ipbd(v, w, k, \lambda)$.
	\end{thm}
	
	It is a very natural question to ask about the existence of various substructures in combinatorial objects, particularly when the substructure is of the same nature as the parent object. 
	
	\begin{defin}
		Let $v$, $w \leq v$, $k \geq 2$, and $\lambda$ be positive integers and let $(V, \B)$ be a $\pbd(v, k, \lambda)$. A \emph{subdesign} $\sbibd(w, k, \lambda)$ of $(V, \B)$ is a pair $(W, \B')$ that itself forms a $\pbd(w, k, \lambda)$ where $W \subseteq V$ is of cardinality $w$ and $\B' \subseteq \B$.
	\end{defin}
	
	A natural question for PBDs is: Given positive integers $v$, $w \leq v$, $k \geq 2$, and $\lambda$, when does there exist a $\pbd(v, k, \lambda)$ with a $\sbibd(w, k, \lambda)$? 
	
	Some of the early work on the existence of IPBDs was motivated by and phrased in terms of the existence of PBDs with subdesigns. For example, the Doyen and Wilson~\cite{subSteiner} paper discussed above was concerned with the existence of Steiner triple systems with subdesigns, a question which they completely resolved. We also remark that the analogous question to the existence of block designs with subdesigns has been solved for other designs, such as Latin squares~\cite{subLS}.
	
	By combining \tref{t:ibibd} and \tref{t:Wilson}, we can asymptotically solve the existence problem for PBDs with subdesigns.
	Suppose that $(V, \B)$ is a $\pbd(v, k, \lambda)$ with $(W, \B')$ as a $\sbibd(w, k, \lambda)$. Then the triple $(V \setminus W, W, \B \setminus \B')$ forms an $\ipbd(v, w, k, \lambda)$ and by definition, $(W, \B')$ forms a $\pbd(w, k, \lambda)$. Therefore, for the existence of a $\pbd(v, k, \lambda)$ with a $\sbibd(w, k, \lambda)$, it is necessary that
	\begin{equation}\label{e:sbibd_cond_1}
		\lambda v(v-1) \equiv \lambda w(w-1) \equiv 0 \bmod k(k-1),
	\end{equation}
	along with \eref{e:ibibd_cond_2} and \eref{e:ibibd_cond_3}.
	Conversely, if there exists an $\ipbd(v, w, k, \lambda)$ and a $\pbd(w, k, \lambda)$, then we can paste the latter design into the hole in the former design to create a $\pbd(v, k, \lambda)$ with a $\sbibd(w, k, \lambda)$. Therefore, by combining \tref{t:ibibd} and \tref{t:Wilson}, we can solve the asymptotic existence of PBDs with subdesigns.
	
	\begin{thm}\label{t:subdesigns}
		For any positive integers $k \geq 2$ and $\lambda$, there exist $v_0 = v_0(k, \lambda)$ and $w_0 = w_0(k,\lambda)$ such that if $v \geq v_0$, $w \geq w_0$, and \eref{e:ibibd_cond_2}, \eref{e:ibibd_cond_3}, and \eref{e:sbibd_cond_1} are satisfied, then there exists a $\pbd(v, k, \lambda)$ with a $\sbibd(w, k, \lambda)$.
	\end{thm}
	
	We remark that the condition $w\ge w_0$ is needed to ensure existence of a $\pbd(w, k, \lambda)$.
	
	\subsection{Combinatorial configurations}
	
	For our proof of \tref{t:ibibd}, we will use the existence of a combinatorial object known as a combinatorial configuration.
	
	\begin{defin}
		Let $v$, $r$, and $k \geq 2$ be positive integers. A \emph{$(v, r, k)$-configuration} is a pair $(V, \B)$ where $V$ is a $v$-set, whose elements are called points, and $\B$ is a collection of $k$-subsets of $V$, called blocks, such that each point occurs in exactly $r$ blocks and each pair of distinct points occurs together in at most one block. We refer to such a pair as a \emph{combinatorial configuration}.
	\end{defin}
	
	There are many different ways to interpret a combinatorial configuration and they have many different names in the literature. For example, a $(v, r, k)$-configuration is equivalent to:
	\begin{itemize}
		
		\item A $v$-vertex, $r$-regular, $k$-uniform, linear hypergraph.
		
		\item A $K_k$-decomposition of of a $v$-vertex, $r(k-1)$-regular graph.
		
		\item A partial linear space with $v$ points and $vr/k$ lines where each line is incident to exactly $k$ points.
		\item A semi-regular bipartite graph of girth at least $6$ where one partite set contains $v$ vertices of degree $r$ and the other contains $vr/k$ vertices of degree $k$.
	\end{itemize}
	
	As is the case with block designs, there are some obvious necessary conditions for the existence of combinatorial configurations. Namely, if a $(v, r, k)$-configuration exists, then
	\begin{align}
		&vr \equiv 0 \bmod k, \text{ and}\label{e:config_cond_1}\\
		&v \geq r(k-1)+1.\label{e:config_cond_2}
	\end{align}
	
	If equality occurs in \eref{e:config_cond_2}, then a $(v, r, k)$-configuration is a $\pbd(v, k, 1)$. 
	
	The asymptotic existence of $(v, r, k)$-configurations when $k$ and $r$ are fixed was determined by Bras-Amor\'os and Stokes~\cite{config_prev}, generalising work of Gropp~\cite{G94}.
	
	\begin{thm}\label{t:config_prev}
		For any positive integers $k \geq 2$ and $r$, there exists $v_0 = v_0(r, k)$ such that if $v \geq v_0$ is a positive integer and \eref{e:config_cond_1} and \eref{e:config_cond_2} are satisfied, then there exists a $(v, r, k)$-configuration.
	\end{thm}
	
	In fact, considered as regular, linear hypergraphs, $(v, r, k)$-configurations have been enumerated for $r = o(v^{1/4})$ in work of Blinovsky and Greenhill~\cite{config_enum}, so, \tref{t:config_prev} can be extended to include such values of~$r$. However, in order to prove \tref{t:ibibd}, we need the existence of $(v, r, k)$-configurations for all $r = o(v)$, which is not covered by the above. We thus extend \tref{t:config_prev} to this case, and in fact, we can obtain the existence of $(v, r, k)$-configurations for all feasible $r$, when $k$ is fixed, so we include the case $r=\Omega(v)$ for the sake of completeness.
	
	\begin{thm}\label{t:config}
		For any positive integer $k \geq 2$, there exists $v_0 = v_0(k)$ such that if $v \geq v_0$ and \eref{e:config_cond_1} and \eref{e:config_cond_2} are satisfied, then there exists a $(v, r, k)$-configuration.
	\end{thm}
	
	\subsection{Notation}
	
	For a positive integer $m$, we denote by $[m]$ the set $\{1, 2, \ldots, m\}$ and we denote by $[m]_0$ the set $\{0\} \cup [m]$. For $\epsilon>0$, we write $x=(1\pm\epsilon)y$ to mean that $(1-\epsilon)y \leq x \leq (1+\epsilon)y$. Throughout this paper, $v$ will always be a positive integer and we will consider $v \to \infty$. All asymptotics will be as $v \to \infty$. We will use standard graph theory notation and terminology without definition throughout.
	
	\subsection{Organisation}
	
	The rest of this paper is organised as follows. In~\sref{s:cc} we prove \tref{t:config}, our result on the existence of combinatorial configurations. Our proof of \tref{t:ibibd} crucially relies on a generalisation of a theorem of Dukes, Ling, and Malloch~\cite{TR} on so called thickly-resolvable block designs. This generalisation follows easily from a very special case of an important theorem of Keevash~\cite{KeevashII}. In~\sref{s:TR}, we state and prove this generalisation. We are then able to prove \tref{t:ibibd} in~\sref{s:main}. Finally, we give a natural direction for future research in~\sref{s:conc}.
	
	\section{Existence of combinatorial configurations}\label{s:cc}
	
	The goal of this section is to prove \tref{t:config}. We distinguish two cases. When $r=o(v)$ (which is the case that we will need for our application in the proof of \tref{t:ibibd}), we will employ the following classical theorem of Hajnal and Szemer\'{e}di~\cite{HS}.
	
	\begin{thm}\label{t:HS}
		Suppose that $v \equiv 0 \bmod k$. Any $v$-vertex graph with minimum degree at least $(k-1)v/k$ contains a set of $v/k$ vertex disjoint copies of~$K_k$.
	\end{thm}
	
	When $r=\Omega(v)$, we use \tref{t:decomp} and \tref{t:reg_quasi} below. 
	Before stating these theorems, we will need some definitions. 
	
	Let $G$ be a graph on $v$ vertices, and let $p:=e(G)/\binom{v}{2}$ be its edge density. Let $c> 0$ and let $m$ be a positive integer. We say that $G$ is \emph{$(c, m)$-typical} if for any $A \subseteq V(G)$ of cardinality at most $m$, 
	\[
	\left|\bigcap_{u \in A} N_G(u)\right| = (1\pm c)p^{|A|}v.
	\]
	We say that $G$ is $K_k$-divisible if:
	\begin{itemize}
		\item $e(G) \equiv 0 \bmod \binom{k}{2}$, and
		\item $\deg_G(u) \equiv 0 \bmod{k-1}$ for all $u \in V(G)$.
	\end{itemize}
	
	Note that being $K_k$-divisible is a necessary condition for the existence of a $K_k$-decomposition. The following theorem asserts that for dense typical graphs, it is also sufficient. This is a special case of a more general theorem on clique decompositions of typical hypergraphs by Keevash~\cite{KeevashI}. For generalizations to decompositions into arbitrary (hyper-)graphs $F$, see~\cite{existence2}.
	
	\begin{thm}\label{t:decomp}
		For any integer $k \geq 3$ and $\alpha \in (0,1]$, there exist $c>0$ and integers $m$ and $v_0$, such that the following holds for all $v\ge v_0$. Any $v$-vertex, $(c, m)$-typical, $K_k$-divisible graph $G$ with $e(G)\ge \alpha v^2$ has a $K_k$-decomposition.
	\end{thm}
	
	We will apply \tref{t:decomp} to a typical regular graph.
	
	\begin{thm}\label{t:reg_quasi}
		Let $m$ be a positive integer, let $\alpha,c>0$, and assume $v\ge v_0(m,\alpha,c)$ is sufficiently large. Then for all $\alpha v \le d\le v-1$ with $dv\equiv 0\mod{2}$, there exists a $d$-regular $v$-vertex graph $G$ that is $(c, m)$-typical.
	\end{thm}
	
	There are many ways to directly obtain \tref{t:reg_quasi}. Since typicality resembles properties of random graphs, it is natural to consider a random graph and show that it has the desired properties with high probability. Indeed, Haber and Krivelevich~\cite[Lemma~4.6]{reg_quasi} showed that a random $d$-regular graph is typical with high probability, which readily implies \tref{t:reg_quasi}. Alternatively, one can also use the binomial random graph model $G(v,p)$, with $p\approx d/v$, where typicality follows easily from Chernoff's bound. One could then either use recent results on the Kim--Vu sandwich conjecture~\cite{BIM25,GIM22, GIM20} to reprove the result of Haber and Krivelevich, or, since we only need \emph{some} $d$-regular typical graph, augment the random graph slightly to make it $d$-regular while preserving typicality.
	We omit further details.	
	
	We now have all the ingredients we need to prove \tref{t:config}.
	
	\begin{proof}[Proof of \tref{t:config}]
		Let $\alpha>0$ be a constant which is small enough in terms of $k$ and let $v$ be sufficiently large.
		We first consider the case when $r\le \alpha v$.
		
		Write $v=mk+s$ for $m,s\in \mathbb{N}$ with $0\le s \le k-1$. Let $V$ be a set of $v$ vertices and let $U_1,\dots,U_r$ be disjoint vertex subsets of $V$ of size $s$. Since $rs\equiv rv \equiv 0 \mod{k}$, we can choose a $K_k$-factor $\mathcal{K}_0$ on $U:=U_1\cup \dots \cup U_r$. 
		Let $G_0$ be obtained from the complete graph on $V$ by removing the edges in $\mathcal{K}_0$. Then for $i \in [r]$, let $\mathcal{K}_i$ be a $K_k$-factor of $G_{i-1}[V \setminus U_i]$ and let $G_i = G_{i-1} - \mathcal{K}_i$. Note that $|V \setminus U_i| \equiv 0 \bmod k$. Also note that $\deg_{G_{i-1}}(v) \geq v-1-(k-1)i$ for any $v \in V$ and hence 
		\[
		\deg_{G_{i-1}[V \setminus U_i]}(v) \geq (v-1)-(k-1)i-s \geq (v-1)-(k-1)r-s \geq \frac{k-1}k(v-s)
		\]
		for sufficiently large $v$ since $r \leq \alpha v$ and $\alpha$ is sufficiently small. Hence the $K_k$-factor $\mathcal{K}_i$ exists by the Hajnal--Szemer\'edi theorem (\tref{t:HS}). Then $\mathcal{K}:=\mathcal{K}_0 \cup \dots \cup \mathcal{K}_r$ is a $v$-vertex graph that consists of edge-disjoint copies of $K_k$. Furthermore, by construction each vertex in $V$ appears in exactly $r$ of the edge-disjoint $K_k$-factors, meaning that $\mathcal{K}$ forms a $(v, r, k)$-configuration.		
		
		Next, we consider the case when $r\ge \alpha v$. Set $d:=r(k-1) \geq \alpha(k-1)v$. First, note that $d \leq v-1$ by \eref{e:config_cond_2} and $vd \equiv 0 \bmod 2$ as a consequence of \eref{e:config_cond_1}. Let $c$ and $m$ be from \tref{t:decomp} so that any $v$-vertex $(c, m)$-typical $K_k$-divisible graph $G$ with $e(G) \geq (\alpha(k-1)/2)v^2$ has a $K_k$-decomposition. By \tref{t:reg_quasi} there exists a $d$-regular $v$-vertex $(c, m)$-typical graph $G$. Note that $G$ has at least $(\alpha(k-1)/2)v^2$ edges and is $K_k$-divisible, since
		\[
		\frac{vr(k-1)}2 \equiv 0 \bmod \frac{k(k-1)}2
		\] 
		by \eref{e:config_cond_1} and $r(k-1) \equiv 0 \bmod k-1$ trivially. It follows that $G$ has a $K_k$-decomposition, which is equivalent to a $(v, r, k)$-configuration.
	\end{proof}
	
	\section{Thickly resolvable designs}\label{s:TR}
	
	For our proof of \tref{t:ibibd}, we will need the notion of a thickly-resolvable block design. Let $v$, $k \geq 2$, $\lambda$, and $\sigma$ be positive integers and suppose that $(V, \B)$ is a $\pbd(v, k, \lambda)$. A \emph{$\sigma$-parallel class} of $(V, \B)$ is a collection of blocks in $\B$ such that each vertex is contained in exactly $\sigma$ of these blocks. We say that $(V, \B)$ is \emph{$\sigma$-resolvable} if $\B$ can be partitioned into $\sigma$-parallel classes. Often, $\sigma$ is referred to as the thickness of the parallel classes and a $\sigma$-resolvable design is referred to as a thickly resolvable design.
	If $\sigma=1$, then $\sigma$-parallel classes and $\sigma$-resolvable designs correspond to the usual notions of parallel classes and resolvable designs. 
	
	Of course, there are some necessary divisibility conditions that must be satisfied for the existence of a thickly-resolvable design. If a $\sigma$-resolvable $\pbd(v, k, \lambda)$ exists, then the following must be satisfied:
	\begin{align}
		&\sigma v \equiv 0 \bmod k, \text{ and}\label{e:sig_cond_1}\\
		&\lambda(v-1) \equiv 0 \bmod \sigma(k-1).\label{e:sig_cond_2}
	\end{align}
	(Note that these two conditions imply~\eref{e:bibd_cond_1} and \eref{e:bibd_cond_2}.)

	Dukes, Ling, and Malloch~\cite{TR} resolved the asymptotic existence of thickly resolvable designs.
	
	\begin{thm}\label{t:TR}
		For any positive integers $k \geq 2$, $\lambda$, and $\sigma$, there exists $v_0 = v_0(k, \lambda, \sigma)$ such that if $v \geq v_0$ is a positive integer and \eref{e:sig_cond_1}, and \eref{e:sig_cond_2} are satisfied, then there exists a $\sigma$-resolvable $\pbd(v, k, \lambda)$. 
	\end{thm}
	
	Recall that a $\pbd(v, k, \lambda)$ is equivalent to a $K_k$-decomposition of $\lambda K_v$. The goal of this section is to prove \tref{t:resolv_graph} below, which generalises \tref{t:TR} to the case where the host graph need not be complete, but rather must satisfy a quasirandomness condition.
	
	Let $G$ be a $v$-vertex loopless multigraph and let $H$ be an $h$-vertex graph. Let $\cH$ be an $H$-decomposition of $G$. A \emph{$\sigma$-parallel class} of $\cH$ is a subset $P \subseteq \cH$ such that every vertex of $G$ occurs in exactly $\sigma$ of the copies of $H$ in $P$. A \emph{$\sigma$-resolvable $H$-decomposition} of $G$ is a pair $(\cH, \P)$ where $\cH$ is an $H$-decomposition of $G$ and $\P$ is a partition of $\cH$ into $\sigma$-parallel-classes.
	
	Throughout this section, we will always denote by $m_G : V(G)^2 \to \mathbb{N}_0$ the edge multiplicity function of a multigraph $G$.
	Let $G$ be a $d$-regular, $v$-vertex, loopless multigraph $G$. For $\epsilon>0$ and a positive integer $s$, we say that $G$ is \emph{$(\epsilon, s)$-super-regular} if for every $S \subseteq V(G)$ of cardinality at most~$s$,
	\[
	\sum_{y \in V(G)} \prod_{x \in S} m_G(x, y) = v(1\pm\epsilon)\left(\frac d{v-1}\right)^{|S|}.
	\]
	
	We are now ready to state our main result for this section.
	
	\begin{thm}\label{t:resolv_graph}
		For positive integers $k \geq 2$, $\lambda$, and $\sigma$ and $\iota>0$, let $s = s(k) = (k+1)2^{50(k+1)^3}$ and suppose that $\sigma \leq s\iota/(2(k-1)(k+1)^2)$. There exists a positive integer $v_0 = v_0(k, \lambda, \sigma)$ and $\epsilon = \epsilon(k, \lambda, \sigma)>0$ such that if $G$ is any $d$-regular $(\epsilon, s)$-super-regular loopless multigraph on $v \geq v_0$ vertices that satisfies \eref{e:sig_cond_1},
		\begin{align}
			&m_G(x, y) \leq \lambda \text{ for all } (x, y) \in V(G)^2,\label{e:TR_cond_mult}\\
			&d \equiv 0 \bmod \sigma(k-1)\label{e:TR_cond_1},\text{ and}\\
			&d \geq \iota(v-1),\label{e:TR_cond_3}
		\end{align}
		then there exists a $\sigma$-resolvable $K_k$-decomposition of $G$.
	\end{thm}
	
	We remark that \tref{t:TR} follows from this by taking $G$ to be the complete $\lambda$-fold graph $\lambda K_v$. The condition \eref{e:TR_cond_1} follows from \eref{e:sig_cond_2}.

	We will deduce \tref{t:resolv_graph} from a powerful theorem of Keevash~\cite{KeevashII}. Before stating that result, we need some definitions.
	
	Let $G$ be a $v$-vertex loopless multigraph and let $(V_1, V_2, \ldots, V_t)$ be a partition of $V(G)$. Let $\tau : V(G) \to [t]$ be defined so that $u \in V_{\tau(u)}$. Let $H$ be an $h$-vertex graph and fix a surjective map $\rho : V(H) \to \{V_i : i \in [t]\}$ that associates each vertex of $H$ to a set $V_i$. For $i \in [t]$, let $U_i = \rho^{-1}(V_i)$. For $u \in V(G)$ and $i \in [t]$, define $\deg_G(u, V_i)$ to be the number of edges (counted with multiplicity) that have $u$ as one endpoint and the other in $V_i$. Similarly, for $u \in V(H)$ and $i \in [t]$, we denote by $\deg_H(u, U_i)$ the number of neighbours of $u$ in $U_i$.
	
	We can identify a copy of $H$ in $G$ with a map $\phi : V(H) \cup E(H) \to V(G) \cup E(G)$ such that $\phi|_{V(H)}$ is an injective map to $V(G)$ and if $uw \in E(H)$, then $\phi(uw)$ is an edge in $G$ with endpoints $\phi(u)$ and $\phi(w)$. We denote the corresponding copy of $H$ in $G$ by $\phi(H)$. We say that an $H$-decomposition $\cH$ of $G$ is an \emph{$(H, \rho)$-decomposition} if $V_{\tau(\phi(u))} = \rho(u)$ for every $u \in V(H)$ and every copy $\phi(H) \in \cH$. 
	
	For $\{i, j\} \subseteq [t]$, let $G_{i, j}$ be the set of edges of $G$ that have one endpoint in $V_i$ and the other in $V_j$. Similarly, define $H_{i, j}$ to be the set of edges $xy \in E(H)$ such that $\{\rho(x), \rho(y)\} = \{V_i, V_j\}$. We say that $G$ is an \emph{$(H, \rho)$-blow-up} if $G_{i, j} \neq \emptyset$ implies that $H_{i, j} \neq \emptyset$. 
	
	We say that $G$ is \emph{$(H, \rho)$-divisible} if:
	\begin{enumerate}[label=\rm{(\alph*)}]
		\item there is an $a \in \mathbb{N}$ such that $|G_{i, j}|=a|H_{i, j}|$ for all $\{i, j\} \subseteq [t]$, and
		\item for every $i \in [t]$ and $u \in V_i$, there are integers $a_x^u$ for $x \in U_i$ such that
		\[
		\deg_G(u, V_j) = \sum_{x \in U_i} a_x^u\deg_H(x, U_j)
		\]
		for every $j \in [t]$.
	\end{enumerate}
	
	For $\{i, j\} \subseteq [t]$, define
	\begin{equation}\label{e:dij}
		d_{i, j} = \begin{cases}
			\frac{|G_{ij}|}{|V_i||V_j|} & \text{if } i \neq j,\\
			\frac{|G_{ii}|}{\binom{|V_i|}{2}} & \text{if } i = j.
		\end{cases}
	\end{equation}
	We say that $G$ is an \emph{$(\epsilon, s)$-super-regular $(H, \rho)$-blow-up} if it is an $(H, \rho)$-blow-up and, for every $S \subseteq V(G)$ of cardinality at most $s$ and every $i \in [t]$,
	\[
	\sum_{y \in V_i}\prod_{x \in S} m_G(x, y) = (1\pm \epsilon)|V_i|\prod_{x \in S} d_{i, \tau(x)}.
	\] 
	
	The following is a very special case of a theorem of Keevash~\cite[Theorem $7.8$]{KeevashII}. The case where $G$ is a simple graph was stated explicitly in~\cite[Theorem 3.6]{OW} and used there in the resolution of the Oberwolfach problem.
	
	\begin{thm}\label{t:decomp2}
		Let $G$ be a $v$-vertex loopless multigraph. Let $(V_1, V_2, \ldots, V_t)$ be a partition of $V(G)$. Let $H$ be an $h$-vertex graph and let $\rho : V(H) \to \{V_i : i \in [t]\}$ be surjective. Let $M \in (0, 1)$. There are positive integers $v_0 = v_0(h)$ and $s = s(h) = h2^{50h^3}$ and a positive $\epsilon = \epsilon(h, M)$ such that if $v \geq v_0$, $G$ is an $(H, \rho)$-divisible $(\epsilon, s)$-super-regular $(H, \rho)$-blow-up, and:
		\begin{enumerate}[label=\rm{(\roman*)}]
			\item $|V_i| \geq h^2|V_j|/s$ for all $\{i, j\} \subseteq [t]$,
			\item $d_{i, j} > M$ for all $\{i, j\} \subseteq [t]$ for which $H_{i, j} \neq \emptyset$, and
			\item $m_G(x, y) < 1/M$ for all $(x, y) \in V(G)^2$,
		\end{enumerate} 
		then $G$ has an $(H, \rho)$-decomposition.
	\end{thm}
	
	With this theorem in hand, we are now ready to prove the main result of this section.
	
	\begin{proof}[Proof of \tref{t:resolv_graph}]
		Let $M \in (0, \min\{1/\lambda, \sigma, \iota\})$ and let $\epsilon = \epsilon(h, M)$ from \tref{t:decomp2}. Also note that $s=s(k+1)$ from \tref{t:decomp2}.
		Let $G$ be a graph satisfying the hypotheses of \tref{t:resolv_graph} with $\epsilon(k, \lambda, \sigma) = \epsilon$. Let $V_1 = V(G)$, let $E = E(G)$, and let $V_2$ be a set of cardinality $d/(\sigma(k-1))$ that is disjoint from $V_1$. Note that $V_2$ is well defined since $d/(\sigma(k-1))$ is an integer by \eref{e:TR_cond_1}.
		Let $G'$ be the multigraph with vertex set $V_1 \cup V_2$ that contains all edges in $G$ along with $\sigma$ copies of each edge $xy$ with $x \in V_1$ and $y \in V_2$. Let $H = K_{k+1}$ on vertex set $\{u_1, u_2, \ldots, u_{k+1}\}$ and define $\rho : V(H) \to \{V_1, V_2\}$ by
		\[
		\rho(u) = \begin{cases}
			V_1 & \text{if } u \neq u_{k+1},\\
			V_2 & \text{if } u = u_{k+1}.
		\end{cases}
		\]
		We claim that the theorem will follow if $G'$ has an $(H, \rho)$-decomposition.
		
		Suppose that $\mathcal{H}'$ is an $(H, \rho)$-decomposition of $G'$. Let $\phi(H) \in \cH'$ be a copy of $H$ and let $u \in V(H)$. Then by definition of an $(H, \rho)$-decomposition, $\phi(u) \in V_1$ if $u \neq k+1$ and $\phi(u) \in V_2$ if $u=k+1$. So every clique $F \in \cH'$ has a unique vertex in $V_2$, which we denote by $y(F)$. Then $\cH = \{F-y(F) : F \in \cH'\}$ is a $K_k$-decomposition of $G$. For $y \in V_2$, define $\P_y' = \{F \in \cH': y(F) = y\}$ and $\P_y = \{F-y : F \in \cH', y(F) = y\}$. Further define $\P = \{\P_y : y \in V_2\}$. We claim that $(\cH, \P)$ is a $\sigma$-resolvable $K_k$-decomposition of $G$. It is clear that every clique in $\cH$ lies in a unique $\P_y$ with $y \in V_2$, meaning that $\P$ is a partition of $\cH$. It remains to prove that each $\P_y$ forms a $\sigma$-parallel class in $\cH$. Let $y \in V_2$ and let $x \in V_1$. Each copy of $H$ in $\P_y'$ containing $x$ contains an edge between $x$ and $y$. Conversely, any edge between $x$ and $y$ is contained in a copy of $H$ in $\P_y'$, meaning that $x$ appears in exactly $\sigma$ copies of $H$ in $\P_y'$. It follows that $x$ appears in exactly $\sigma$ copies of $K_k$ in $\P_y$. Therefore, $\P_y$ is a $\sigma$-parallel class and so $(\cH, \P)$ is a $\sigma$-resolvable $K_k$ decomposition of $G$, as desired.		
		Thus, to complete the proof, it suffices to show that $G'$ has an $(H, \rho)$-decomposition. For this, we use \tref{t:decomp2}. 
		
		We first verify that $G'$ is $(H, \rho)$-divisible. Observe that
		\[
		|G'_{1, 1}| = |E| = \frac{dv}2 = \frac{dv}{k(k-1)}\binom{k}{2} = \frac{dv}{k(k-1)}|H_{1, 1}|
		\]
		and $dv/(k(k-1))$ is an integer by \eref{e:TR_cond_1} and \eref{e:sig_cond_1}. Also,
		\[
		|G'_{1, 2}| = \frac{dv}{k-1} = \frac{dv}{k(k-1)}k = \frac{dv}{k(k-1)}|H_{1, 2}|,
		\]
		meaning that condition (a) of $(H, \rho)$-divisibility is satisfied, since $H_{2, 2} = \emptyset$. Let $x \in V_1$. Then $\deg_{G'}(x, V_2) = \frac d{k-1}$ and $\deg_H(u_i, U_2) = 1$ for all $i \in [k]$. Therefore, there are integers $a_{u_i}^x$ for each $i \in [k]$ such that 
		\[
		\deg_{G'}(x, V_2) = \sum_{i=1}^{k} a_{u_i}^x\deg_H(u_i, U_2).
		\]
		Next, observe that $\deg_{G'}(x, V_1) = d = (k-1) \deg_{G'}(x, V_2)$ and that $\deg_H(u_i, U_1) = k-1 = (k-1)\deg_H(u_i, U_2)$ for all $i \in [k]$. Therefore,
		\[
		\sum_{i=1}^{k} a_{u_i}^{x}\deg_H(u_i, U_1) = (k-1)\sum_{i=1}^{k} a_{u_i}^{x}\deg_H(u_i, U_2) = (k-1) \deg_{G'}(x, V_2) = \deg_{G'}(x, V_1).
		\]
		Now suppose that $x \in V_2$ and note that $\deg_{G'}(x, V_1) = \sigma v \equiv 0 \bmod k$ from \eref{e:sig_cond_1}. Since $\deg_H(u_{k+1}, U_1)=k$, it follows that there is an integer $a_{u_{k+1}}^x$ for which 
		\[
		\deg_{G'}(x, V_1) = a_{u_{k+1}}\deg_H(u_{k+1}, U_1).
		\]
		Finally, note that $\deg_{G'}(x, V_2) = 0 = \deg_H(u_{k+1}, U_2)$, which trivially implies that
		\[
		\deg_{G'}(x, V_2) = a_{u_{k+1}}^x\deg_H(u_{k+1}, U_2).
		\]
		We have thus shown condition (b) of $(H, \rho)$-divisibility.
		
		Next, we show that $G'$ is an $(H, \rho)$-blow-up. All edges in $G'$ either lie in $V_1$ or have one endpoint in $V_1$ and one endpoint in $V_2$. Since both $H_{1, 1}$ and $H_{1, 2}$ are non-empty, the claim follows.
		
		Next, we prove that $G'$ is an $(\epsilon, s)$-super-regular $(H, \rho)$-blow-up. 
		For $\{i, j\} \subseteq \{1, 2\}$, let $d_{i, j}$ be defined as in \eref{e:dij}.
		Let $S \subseteq V_1 \cup V_2$ be of cardinality at most $s$ and let $i \in \{1, 2\}$. First suppose that $i=2$. If $S \cap V_2 \neq \emptyset$, then
		\begin{equation}\label{e:typ1}
			\sum_{y \in V_2} \prod_{x \in S} m_{G'}(x, y) = 0 = |V_2|\prod_{x \in S} d_{2,\tau(x)},
		\end{equation}
		since $d_{2, 2} = 0$. If $S \subseteq V_1$, then
		\begin{equation}\label{e:typ2}
			\sum_{y \in V_2} \prod_{x \in S} m_{G'}(x, y) = |V_2|\sigma^{|S|} = |V_2|d_{2, 1}^{|S|} = |V_2|\prod_{x \in S} d_{2,\tau(x)}.
		\end{equation}
		Now suppose that $i=1$. Let $s_1 = |S \cap V_1|$ and let $s_2 = |S \cap V_2|$. Then
		\begin{equation}\label{e:typ3}
			\sum_{y \in V_1}\prod_{x \in S} m_{G'}(x, y) = \sigma^{s_2} \sum_{y \in V_1}\prod_{x \in S \cap V_1} m_{G'}(x, y) = (1\pm\epsilon)|V_1|\left(\frac d{v-1}\right)^{s_1}\sigma^{s_2} = (1\pm\epsilon)|V_1|\prod_{x \in S} d_{1, \tau(x)},
		\end{equation}
		since $d_{1, 1} = d/(v-1)$ and $G$ is $(\epsilon, s)$-super-regular by assumption. By combining \eref{e:typ1}, \eref{e:typ2}, and \eref{e:typ3}, we conclude that $G'$ is an $(\epsilon, s)$-super-regular $(H, \rho)$-blow-up.
		
		Next, we verify that conditions (i)--(iii) of \tref{t:decomp2} hold. First, we note that
		\[
		\frac{|V_1|}{|V_2|} = \frac {v\sigma(k-1)}{d} \leq \frac{2\sigma(k-1)}{\iota} \leq \frac{s}{(k+1)^2}
		\]
		by \eref{e:TR_cond_3} and the fact that $\sigma \leq s \iota/(2(k-1)(k+1)^2)$. Also,
		\[
		\frac{|V_2|}{|V_1|} = \frac d{v\sigma(k-1)} \leq \frac1{\sigma(k-1)} \leq \frac s{(k+1)^2},
		\]
		since $s = (k+1)2^{50(k+1)^3}$. Therefore, condition (i) of \tref{t:decomp2} holds.		
		Next, notice that $d_{1, 1} = d/(v-1) \geq \iota > M$ and $d_{1, 2} = \sigma > M$ by definition of $M$. So condition (ii) of \tref{t:decomp2} is satisfied. Finally, we note that for all $(x, y) \in V(G')^2$,
		\[
		m_{G'}(x, y) \leq \lambda < \frac1M
		\]
		by definition of $M$. So condition (iii) of \tref{t:decomp2} is satisfied. We have thus fulfilled all requirements to apply \tref{t:decomp2} to determine that $G'$ has an $(H, \rho)$-decomposition, which proves the theorem.
	\end{proof}
	
	\section{Existence of incomplete block designs}\label{s:main}
	
	In this section, we prove our main result. The proof will work as follows. Let $V$ be the point set of the IPBD that we will construct and let $W \subseteq V$ be the hole. We begin with the $\lambda$-fold complete graph $\lambda K_{v-w}$ on $V \setminus W$. We remove a $(v, r, k)$-configuration from $K_{v-w}$ for some $r$ so that the remaining graph $G$ is regular of degree $\lambda(k-2)w$. We then use \tref{t:resolv_graph} to find a $\lambda$-resolvable $K_{k-1}$-decomposition of $G$, which has $w$ parallel classes. We then associate to each $w \in W$ a parallel class $P_w$ of this decomposition. We extend each block in $P_w$ by adding $w$. Combining this new design with our removed combinatorial configuration forms the desired $\ipbd(v, w, k, \lambda)$. We remark that this general method, using a resolvable design with block size $k-1$ to build an incomplete design with block size $k$, has been used before (see, e.g.~\cite{TR}) to prove the existence of IPBDs satisfying equality in \eref{e:ibibd_cond_3}. The existence of such IPBDs was one of the motivations for the study of thickly resolvable designs in~\cite{TR}.
	
	\begin{proof}[Proof of \tref{t:ibibd}]
		If $k=2$, then the theorem is trivial, thus we may assume that $k \geq 3$. Let $V = [v]$ and let $W = [w] \subseteq V$. Let $\epsilon_2 = \epsilon(k-1, \lambda, \lambda)$ and $s = s(k-1) = k2^{50k^3}$ from \tref{t:resolv_graph}.	Let $\epsilon_1 > 0$ be such that
		\[
		\epsilon_1 \leq \min\left\{\frac{k-2}\lambda, \frac{2\epsilon_2(k-2)}{s\lambda}, (k-2)\left(1-\left(\frac1{1+\epsilon_2}\right)^{1/s}\right)\right\}.
		\]
		By \tref{t:ibibd_prev}, we may assume that $v \leq w(k-1+\epsilon_1)+1$. 
		
		Let $r = \lambda(v-1-(k-1)w)/(k-1)$. The first step is to prove that there exists a $(v-w, r, k)$-configuration, for which we use \tref{t:config}.
		Note that \eref{e:ibibd_cond_3} implies that $r \geq 0$ whilst \eref{e:ibibd_cond_1} implies that $r$ is an integer. Furthermore, 
		\[
		r(v-w)(k-1) = (v-w)(v-1-(k-1)w) \equiv \lambda(v(v-1) - w(w-1)) \equiv 0 \bmod k(k-1), 
		\]
		by \eref{e:ibibd_cond_2}. It follows that $r(v-w) \equiv 0 \bmod k$. Also,
		\begin{equation}\label{e:r_ineq2}
			r = \frac{\lambda(v-1-(k-1)w)}{k-1} \leq \frac{\lambda\epsilon_1 w}{k-1} \leq \frac{(k-2)w}{k-1} = \frac{(k-1)w-w}{k-1} \leq \frac{v-w-1}{k-1},
		\end{equation}
		where to obtain the first inequality we have used the fact that $v \leq (k-1+\epsilon_1)w+1$, to obtain the second we have used that $\epsilon_1 \leq (k-2)/\lambda$, and to obtain the third we have used that $w \leq (v-1)/(k-1)$. It follows from \tref{t:config} that if $v-w$ is sufficiently large, which occurs when $v$ is sufficiently large, then there exists a $(v-w, r, k)$-configuration with point set $V \setminus W$, say $(V \setminus W, \B_1)$. 
		
		Recall that we can consider a $(v-w, r, k)$-configuration as a decomposition of a $(v-w)$-vertex, $r(k-1)$-regular graph into copies of $K_k$. Let $G_1$ be the graph corresponding to the $(v-w, r, k)$-configuration $(V \setminus W, \B_1)$ and let $G_2 = \lambda K_{v-w} - G_1$ where we consider the vertex set of $\lambda K_{v-w}$ to be $V \setminus W$. The next step is to prove that $G_2$ has a $\lambda$-resolvable $K_{k-1}$-decomposition, which we do by employing \tref{t:resolv_graph}.
		
		Observe that $G_2$ is $d$-regular where
		\begin{equation}\label{e:d_mod}
			d = \lambda(v-w-1)-r(k-1) = \lambda(k-2)w \equiv 0 \bmod \lambda(k-2).
		\end{equation}
		Also note that
		\begin{equation}\label{e:d_ineq_1}
			d = \lambda(v-w-1)-(k-1)r \geq \lambda(v-w-1)-\lambda\epsilon_1 w \geq \lambda(v-w-1)\left(1-\frac{\epsilon_1}{k-2}\right)
		\end{equation}
		where we have used \eref{e:r_ineq2} for the first inequality and the fact that $w \leq (v-1)/(k-1)$ for the second. Set $\iota = \lambda(1-\epsilon_1/(k-2))/2$ and note that $\lambda \leq s\iota/(2(k-2)k^2)$ since $s = k2^{50k^3}$. Also note that $m_{G_2}(x, y) \leq \lambda$ trivially for all $(x, y) \in V(G_2)^2$. Observe that 
		\begin{equation}\label{e:lambdav-w_mod}
			\lambda(v-w) \equiv 0 \bmod k-1,
		\end{equation}
		by \eref{e:ibibd_cond_1}, so that \eref{e:TR_cond_1} is satisfied with $\lambda$ playing the role of $\sigma$, $v-w$ playing the role of $v$, and $k-1$ playing the role of $k$. To employ \tref{t:resolv_graph}, it remains to verify that $G_2$ is $(\epsilon_2, s)$-super-regular. Let $S$ be a non-empty subset of $V(G_2)$ of cardinality $s' \leq s$. Note that by \eref{e:d_ineq_1}, the number of pairs $(x, y) \in S \times V(G_2)$ for which $m_{G_2}(x, y) \neq \lambda$ is 
		\[
		r(k-1)s' \leq \frac{s\lambda\epsilon_1(v-w-1)}{k-2} \leq \epsilon_2(v-w),
		\]
		by definition of $\epsilon_1$. Therefore,
		\[
		\sum_{y \in V(G)} \prod_{x \in S} m_{G_2}(x, y) \geq (1-\epsilon_2)(v-w)\lambda^{|S|} \geq (1-\epsilon_2)(v-w)\left(\frac d{v-w-1}\right)^{|S|}.
		\]
		Furthermore, by the definition of $\epsilon_1$ and \eref{e:d_ineq_1},
		\[
		\sum_{y \in V(G)} \prod_{x \in S} m_{G_2}(x, y) \leq (v-w)\lambda^{|S|} \leq (1+\epsilon_2)(v-w)\left(\lambda\left(1-\frac{\epsilon_1}{k-2}\right)\right)^{|S|} \leq (1+\epsilon_2)(v-w)\left(\frac d{v-w-1}\right)^{|S|},
		\]
		as required to prove that $G_2$ is $(\epsilon_2, s)$-super-regular. We have thus proven that $G_2$ satisfies all conditions of \tref{t:resolv_graph} as long as $v-w$ is sufficiently large, which happens when $v$ is sufficiently large. Therefore, there is a $\lambda$-resolvable $K_{k-1}$-decomposition of $G_2$, say $(\cH, \P')$. 
		
		To complete the proof, we use $(\cH, \P')$ to build our desired IPBD.
		Note that $|\P'| = d/(\lambda(k-2)) = w$ by \eref{e:d_mod}, so we can write $\P' = \{P_1', P_2', \ldots, P_w'\}$. For a copy $F$ of $H$ in $\cH$, let $B(F)$ denote the vertex set of $F$. Let $\B_2' = \{B(F) : F \in \cH\}$. For $i \in [w]$, let $P_i = \{B(F) : F \in P_i'\}$ and label the elements in $P_i$ by $B_{i, 1}', B_{i, 2}', \ldots, B_{i, t}'$ where $t = \lambda(v-w)/(k-1)$. For each $i \in [w]$ and $j \in [t]$, let $B_{i, j} = B_{i, j}' \cup \{i\}$ and let 
		\[
		\B_2 = \bigcup_{i \in [w]} \bigcup_{j \in [t]} B_{i, j}.
		\]
		Also define $\B = \B_1 \cup \B_2$ and note that every element of $\B$ is a collection of $k$-subsets of $V$, by construction. We claim that $(V, W, \B)$ is an $\ipbd(v, w, k, \lambda)$. 
		
		Each block in $\B_1$ is contained within $V \setminus W$ and each block in $\B_2$ contains a unique element of $W$ by construction. It follows that no pair of distinct elements from $W$ appear together in a block. Now let $x$ and $y$ be distinct elements from $V \setminus W$. Let $\ell$ be the number of blocks in $\B_1$ that contain $\{x, y\}$. By the definition of a combinatorial configuration, $\ell \in \{0, 1\}$. Then in $G_2$, the edge $xy$ occurs with multiplicity $\lambda-\ell$. Since $\cH$ is a $K_{k-1}$-decomposition of $G_2$, it follows that there are $\lambda-\ell$ blocks in $\B_2'$ that contain $\{x, y\}$ and so there are $\lambda-\ell$ blocks in $\B_2$ that contain $\{x, y\}$. So $\{x, y\}$ is contained in exactly $\lambda$ blocks in $\B$. Now let $x \in V \setminus W$ and let $y \in W$. By the definition of a $\lambda$-parallel class, $x$ occurs in exactly $\lambda$ blocks in $P_y$, say $B_{y, j_1}', \ldots, B_{y, j_\lambda}'$. Then $\{x, y\}$ is contained in each of $B_{y, j_1}, \ldots, B_{y, j_\lambda}$. Furthermore, since the only blocks containing $y$ are those of the form $B_{y, j}$ with $j \in [t]$, it follows that $B_{y, j_1}, \ldots, B_{y, j_\lambda}$ are the only blocks containing $\{x, y\}$. We have thus proven that $(V, W, \B)$ is an $\ipbd(v, w, k, \lambda)$, proving the theorem.		
	\end{proof}
	
	\section{Concluding remarks}\label{s:conc}
	
	In this section, we discuss a natural direction for future research.
	
	\begin{defin}
		Let $t$, $v$, $k \geq t$, and $\lambda$ be positive integers. A \emph{$t$-$(v, k, \lambda)$ design} is a pair $(V, \B)$ where $V$ is a $v$-set and $\B$ is a collection of $k$-subsets of $V$ such that every $t$-subset of $V$ is contained in exactly $\lambda$ elements of $\B$.
	\end{defin}
	
	So a $\pbd(v, k, \lambda)$ is a $2$-$(v, k, \lambda)$ design. Analogous as in the $t=2$ case, there are some necessary divisibility conditions required for the existence of a $t$-$(v, k, \lambda)$ design. Explicitly, if a $t$-$(v, k, \lambda)$ design exists, then
	\begin{equation}\label{e:divis}
		\binom{k-i}{t-i} \equiv 0 \bmod \lambda\binom{v-i}{t-i} \text{ for all } i \in [t-1]_0.
	\end{equation}
	In a major breakthrough for mathematics, in 2014 Keevash~\cite{KeevashI} proved that the conditions in \eref{e:divis} are asymptotically sufficient for the existence of $t$-$(v, k, \lambda)$ designs for all $t \geq 2$, generalising \tref{t:Wilson}.
	
	\begin{thm}\label{t:existence}
		For any positive integers $t$, $k \geq t$, and $\lambda$, there exists a $v_0 = v_0(t, k, \lambda)$ such that if $v \geq v_0$ is a positive integer and \eref{e:divis} is satisfied, then there exists a $t$-$(v, k, \lambda)$ design.
	\end{thm}
	
	\tref{t:existence} now has several proofs~\cite{existence3, existence2, existence4}. A natural direction for future research is to generalise \tref{t:ibibd} to $t$-$(v, k, \lambda)$ designs. The natural notion of a $t$-$(v, k, \lambda)$ incomplete design is given by the following definition.
	
	\begin{defin}
		Let $t$, $v$, $w \leq v$, $k \geq t$, and $\lambda$ be positive integers. A \emph{$t$-$(v, w, k, \lambda)$ incomplete design} is a triple $(V, W, \B)$ where $V$ is a $v$-set, $W \subseteq V$ is of cardinality $w$, and $\B$ is a collection of $k$-subsets of $V$ such that:
		\begin{itemize}
			\item no $t$-subset of $W$ is contained in any element of $\B$, and
			\item every $t$-subset of $V$ that is not contained in $W$ is contained in exactly $\lambda$ elements of $\B$.
		\end{itemize}
	\end{defin}
	
	As is the case when $t=2$, there are some obvious necessary conditions that must be satisfied for a $t$-$(v, k, \lambda)$ incomplete design to exist. Explicitly, if a $t$-$(v, w, k, \lambda)$ incomplete design exists, then 
	\begin{equation}\label{e:gen_cond_1}
		\lambda\left(\binom{v}{t}-\binom{w}{t}\right) \equiv 0 \bmod \binom{k}{t}
	\end{equation}
	and for $i \in [t-1]$,
	\begin{equation}\label{e:gen_cond_2}
		\lambda\binom{v-i}{t-i} \equiv \lambda\binom{w-i}{t-i} \equiv 0 \bmod \binom{k-i}{t-i}.
	\end{equation}
	Furthermore, 
	\begin{equation}\label{e:gen_cond_3}
		v \geq (k-t+1)w-(k-t)(t-2)+1.
	\end{equation}
	The proof of \eref{e:gen_cond_1} and \eref{e:gen_cond_2} follow from simple counting arguments and the proof of \eref{e:gen_cond_3} can be found in~\cite{KR02}.
	
	The conditions \eref{e:gen_cond_1}, \eref{e:gen_cond_2}, and \eref{e:gen_cond_3} are equivalent to \eref{e:ibibd_cond_1}, \eref{e:ibibd_cond_2}, and \eref{e:ibibd_cond_3}, respectively, when $t=2$, and thus \tref{t:ibibd} says that these obvious necessary conditions are asymptotically sufficient for the existence of a $2$-$(v, w,k,\lambda)$ incomplete design. Also, it is known that for all fixed $t$ and $k$, there exist infinitely many $t$-$(v, w,k,\lambda)$ incomplete designs where equality is achieved in \eref{e:gen_cond_3} where $\lambda = \lambda(t, k, w)$ may vary with $t$, $k$, and $w$~\cite{AKLR02, KR02}.	
	It would be interesting to see whether \eref{e:gen_cond_1}, \eref{e:gen_cond_2}, and \eref{e:gen_cond_3} are asymptotically sufficient for the existence of $t$-$(v, w,k,\lambda)$ incomplete designs for any fixed $t$, $k$, and $\lambda$.

	\section*{Statement on AI use}
	No generative AI tools were used.

	\section*{Acknowledgements}
	
	The first author was funded by the Deutsche Forschungsgemeinschaft (DFG, German Research Foundation) under Germany's Excellence Strategy – The Berlin Mathematics Research Center MATH+ (EXC-2046/2, project ID: 390685689). The second author was partially funded by the Deutsche Forschungsgemeinschaft (DFG, German Research Foundation) — 542321564.
	
	Part of this work was done while JA was visiting the University of Passau in May 2026, and the author is grateful to the institution for its hospitality.
	
	\printbibliography
	
\end{document}